\documentclass[11pt,reqno]{amsart}
\usepackage[letterpaper,textwidth=6.15in,textheight=8.75in,centering]{geometry}
\usepackage{amsfonts}
\usepackage{amsmath}
\usepackage{amssymb}
\usepackage{xcolor}
\usepackage{graphicx}
\usepackage{tikz}
\usepackage{float}
\usepackage[hidelinks,bookmarksnumbered]{hyperref}

\def\a{\alpha}

\def\D{{\mathbb D}}  \def\T{{\mathbb T}}
\def\C{{\mathbb C}}  
\def\R{{\mathbb R}}  

\def\ca{{\mathcal A}}

    \def\cl{{\mathcal L}}

\def\({\left(}       \def\){\right)}

\def\Re{{\rm Re}\,}  \def\Im{{\rm Im}\,}

\newtheorem{thm}{\sc Theorem}
\newtheorem{prop}[thm]{\sc Proposition}
\newtheorem{lem}[thm]{\sc Lemma}

\newtheorem{rk}[thm]{\sc Remark}
\newenvironment{pf}{\noindent{\textit{Proof. }}}{$\Box$ }

\begin{document}

\title[The Schwarzian norm of convex harmonic mappings]
{The Schwarzian norm of convex harmonic mappings}

\author[R. Hern\'andez]{Rodrigo Hern\'andez}
\address{Facultad de Ingenier\'ia y Ciencias, Universidad Adolfo Ib\'a\~nez.
Av. Padre Hurtado 750, Vi\~na del Mar, Chile.}
\email{rodrigo.hernandez@uai.cl}

\author[M. J. Mart\'in]{Mar\'ia J. Mart\'in}
\address{Departamento de An\'alisis Matem\'atico \& IMAULL,
Universidad de La Laguna. Av. Astrof\'isico Francisco S\'anchez, s/n.
38200, La Laguna, Tenerife, Spain.}
\email{maria.martin@ull.es}

\date{\today}
\thanks{This research was supported by Grant PID2024-160185NB-I00
funded by MICIU/AEI/10.13039/501100011033 and by FEDER, UE}

\begin{abstract}
We show that the Schwarzian norm of every convex harmonic mapping
in the unit disk is bounded by the sharp constant $4$. This is the
harmonic analogue of Nehari's classical bound $2$ for convex analytic
functions. We also characterize the mappings for which
the bound $4$ is attained in the disk.
\end{abstract}

\maketitle

\section*{Introduction}

An analytic function $\varphi$ in the unit disk $\D$ is said to be
\emph{convex} if it is univalent (injective) and $\varphi(\D)$ is
a convex domain.
Nehari~\cite{N} proved that every convex analytic function
$\varphi$ in $\D$ satisfies
\begin{equation}\label{eq-SchNehari}
 \|S(\varphi)\|=\sup_{z\in\D}\,(1-|z|^2)^2\,
 |S(\varphi)(z)|\leq 2,
\end{equation}
where
\[
 S(\varphi)=\left(\frac{\varphi''}{\varphi'}\right)'
       -\frac12\left(\frac{\varphi''}{\varphi'}\right)^2
\]
is the Schwarzian derivative of $\varphi$. The constant $2$
is sharp, as shown by the function
\begin{equation}\label{eq-phi0}
 \varphi_0(z)=\frac12\log\frac{1+z}{1-z},
 \qquad z\in\D,
\end{equation}
which maps $\D$ conformally onto the strip
$\{w\in\C:|\Im\{w\}|<\pi/4\}$ and satisfies
$S(\varphi_0)(0)=2$.

\par\smallskip
Nehari's proof of \eqref{eq-SchNehari} is based on the
approximation of convex domains by polygons and the use of
the Schwarz--Christoffel formula. In fact, his argument
gives the stronger estimate
\begin{equation}\label{eq-NehariStrong}
 |S(\varphi)(0)|+\frac12|\varphi''(0)|^2\leq 2
\end{equation}
for convex analytic functions normalized by $\varphi'(0)=1$
(see \cite[formula~(7)]{N}). By the invariance properties of the
Schwarzian derivative, it is easy to check that
\eqref{eq-NehariStrong} implies \eqref{eq-SchNehari}.
A short proof of both \eqref{eq-SchNehari} and
\eqref{eq-NehariStrong}, based on the Schwarz lemma,
was later given by Chuaqui, Duren, and Osgood~\cite{CDO}.

\par\smallskip
Our aim is to obtain the sharp analogue of \eqref{eq-SchNehari}
for convex harmonic mappings, that is, univalent harmonic
mappings in $\D$ onto convex domains. We consider the harmonic
Schwarzian derivative $S_H$ introduced in~\cite{HM}
(see Section~\ref{sec-normalization} below).

\par\smallskip
In \cite[Proposition~2]{HM}, we proved that $ \|S_H(f)\|=\sup_{z\in\D}\,(1-|z|^2)^2\,|S_H(f)(z)|
 \leq 6$
for every convex harmonic mapping $f$ in $\D$. In the same paper (see \cite[Example~3]{HM}),
we also showed that the harmonic mapping
$f_0=h_0+\overline{g_0}$ given by
\begin{equation}\label{eq-strip}
 h_0'(z)=\frac{1}{(1-z^2)^2},\qquad
 g_0'(z)=\frac{z^2}{(1-z^2)^2},\qquad
 h_0(0)=g_0(0)=0
\end{equation}
satisfies $S_H(f_0)(0)=4$, showing that the sharp upper
bound for the Schwarzian norm cannot be less than $4$.
\par\smallskip
Remarkably, $f_0$ maps $\D$ onto the same parallel strip
as the function $\varphi_0$ in \eqref{eq-phi0}
(see \cite[Sec.~3.4]{Dur-harm}), although $f_0$ is not
analytic.
In fact, the two mappings are related by the identity
$h_0-g_0=\varphi_0$. 

\par\smallskip
Our first theorem gives the sharp upper bound for the norm of the Schwarzian derivative of convex harmonic mappings.

\begin{thm}\label{thm-main}
Let $f$ be a convex harmonic mapping in $\D$. Then
\begin{equation}\label{eq-main}
 \|S_H(f)\|\leq 4.
\end{equation}
The constant $4$ is sharp. Moreover, for $z_0\in\D$,
$(1-|z_0|^2)^2\,|S_H(f)(z_0)|=4$
if and only if $f=A\circ f_0\circ\varphi$, where $f_0$ is
given by \eqref{eq-strip}, $\varphi$ is an automorphism of
$\D$ with $\varphi(z_0)=0$, and $A$ is a locally univalent
affine harmonic mapping.
\end{thm}

\par\smallskip
As in the analytic case, we will deduce
the norm estimate in Theorem~\ref{thm-main} from a stronger
inequality at the origin, in the spirit of
\eqref{eq-NehariStrong}.
In the notation of \cite{C-SS}, we denote by $K_H^0$ the class of
orientation-preserving convex harmonic mappings
$f=h+\overline g$ in $\D$, where $h$ and $g$ are analytic
in $\D$ and
\begin{equation}\label{eq-normalized}
 h(0)=g(0)=g'(0)=0,\qquad h'(0)=1.
\end{equation}
In particular, the dilatation $\omega=g'/h'$ of every
mapping in $K_H^0$ vanishes at the origin.

\begin{thm}\label{thm-strong}
Let $f=h+\overline g\in K_H^0$ have dilatation $\omega$.
Then
\begin{equation}\label{eq-strong}
 \Re\{S(h)(0)\}
 +\frac12\big(\Re\{h''(0)\}\big)^2
 +\frac16\big(\Im\{h''(0)\}\big)^2
 +|\omega'(0)|^2\leq 4.
\end{equation}
Therefore, we have
\begin{equation}\label{eq-consequence}
 |S_H(f)(0)|+\frac16|h''(0)|^2+|\omega'(0)|^2\leq 4.
\end{equation}
\end{thm}

\par\smallskip
Our approach to the proof of these results combines
two ideas: Nehari's polygonal approximation and the
use of analytic shears, which play a central role in
the theory of convex harmonic mappings.

\par\smallskip
Following Nehari, we begin by reducing the problem to
the case of mappings onto convex polygons.
There is, however, a fundamental difference between the
analytic and the harmonic settings. While the conformal mappings given by the
Schwarz--Christoffel formula take arcs of the unit
circle onto the sides of the polygon,
our approximating mappings collapse entire arcs to individual boundary points of the polygon (in the sense of radial limits).
More precisely, we consider Poisson integrals of step
functions whose values on consecutive arcs of the unit
circle are points on the boundary of a convex polygon, listed in
counterclockwise order.
Such boundary behavior is incompatible with analyticity
and univalence: a bounded analytic function with constant
radial limits on a set of positive measure is necessarily
constant (see \cite[Sec.~2.2]{Duren-Hp}).

\par\smallskip
Although explicit expressions for the derivatives of the
analytic and co-analytic parts of these polygonal mappings
are available (see \cite{Dur-harm}), the number of vertices
of the polygon makes a direct approach to the problem
rather difficult. It is therefore natural to ask whether
one can reduce the number of distinct boundary values without decreasing
the quantity to be maximized. The classical shear construction of Clunie and Sheil-Small~\cite{C-SS}
suggests a natural way of carrying
out such a reduction, as we now explain.
\par\smallskip
Recall that if 
$f=h+\overline g$ is an orientation-preserving convex harmonic mapping, then,
for each $\theta\in\R$, the analytic function $ \varphi_\theta=h-e^{2i\theta}g$
is univalent and maps $\D$ onto a domain convex in the
direction $e^{i\theta}$.
Thus, associated with each convex harmonic mapping there
is a whole family of analytic univalent functions.
The study of families of convex harmonic mappings sharing
a common analytic shear has proved useful in other
extremal problems for this class, as illustrated by our recent
work with Efraimidis~\cite{growth}. This motivates the use of variations of polygonal mappings
that leave one of their analytic shears unchanged.

\par\smallskip
The Poisson integral representation provides a particularly
simple way of constructing such variations.
Once the partition of the unit circle is fixed, the
Poisson integral depends linearly on the values of the
step function. We can then let these values slide along
parallel lines while preserving the normalization
\eqref{eq-normalized}.
If the direction of these lines is $e^{i\theta}$, the
corresponding variations leave the analytic shear
$h-e^{2i\theta}g$ unchanged.
In particular, the changes in the analytic and co-analytic
parts are closely related.

\par\smallskip
This brings us to the form of inequality \eqref{eq-strong}.
In view of Nehari's inequality \eqref{eq-NehariStrong},
it is natural to seek a stronger estimate for the
Schwarzian derivative of $f=h+\overline g$ at the origin involving the second
derivative of the analytic part $h$.
However, for our variational argument to work, we also
need to take into account the simultaneous changes in
the co-analytic part $g$.
Since the normalization \eqref{eq-normalized} gives
$\omega'(0)=g''(0)$, the term $|\omega'(0)|^2$ in
\eqref{eq-strong} provides a way of doing so.

\par\smallskip
More precisely, let $\cl$ denote the functional given
by the left-hand side of \eqref{eq-strong}. We will see that 
under the variations we consider, the quantities
$h'''(0)$, $h''(0)$, and $g''(0)$ depend affinely on
the parameter of the variation. Moreover, since an
analytic shear is preserved, the changes in $h''(0)$
and $g''(0)$ have the same modulus.
The additional quadratic terms in \eqref{eq-strong} are chosen
so as to obtain a stronger inequality while ensuring that
$\cl$ is convex under these variations.
The term $|\omega'(0)|^2$ compensates for the negative
quadratic contribution involving the real part of
$h''(0)$, while the term involving the imaginary part
gives a further strengthening of the inequality,
without destroying the convexity of $\cl$.

\par\smallskip
Combining the convexity of $\cl$ with a geometric
argument, we will show that, for each fixed partition
of the unit circle, the maximum of $\cl$ is attained
by a mapping whose boundary function takes exactly
three distinct values.
The reduction requires some care, since, as the boundary values
slide, some of them may end up in the interior of a side
of the resulting polygon. Thus, even when the image is
a triangle, the corresponding step function may still
take more than three values. Once the reduction to three
distinct values has been achieved, inequality
\eqref{eq-strong} follows from an elementary calculation. 

\par\smallskip
The characterization of the mappings attaining
equality in Theorem~\ref{thm-main} is obtained
by a different argument, combining
\eqref{eq-consequence} with classical results
on analytic functions convex in one direction.
%\rev{The reduction applies more generally to continuous
%functionals that are convex under the same displacements.
%\rev{We will use} this observation to characterize the mappings
%for which equality holds at a point of the disk.}

\par\smallskip
The paper is organized as follows.
Section~\ref{sec-normalization} contains some preliminaries,
the reduction of the problem to an inequality at the origin,
and the definition of the functional $\cl$ associated with
\eqref{eq-strong}.
Section~\ref{sec-polygon} is devoted to the polygonal
approximation and the proof of \eqref{eq-strong} in the
case of three distinct boundary values.
In Section~\ref{sec-sliding}, we establish the convexity
of $\cl$ under parallel displacements preserving the
normalization and carry out the reduction to three
distinct boundary values. Finally, in
Section~\ref{sec-reduction}, we complete the proofs
of the main theorems.

\section{Preliminaries and reduction to the origin}
\label{sec-normalization}

We begin by recalling some basic facts about harmonic
mappings and the harmonic Schwarz\-ian derivative.
We then reduce the norm estimate in
Theorem~\ref{thm-main} to an inequality at the origin
for mappings in $K_H^0$ and introduce the functional
$\cl$ associated with 
\eqref{eq-strong}.

\subsection{Harmonic mappings}\label{ssec-harmonic}
Every harmonic mapping $f$ in the unit disk $\D$ can be written as $f=h+\overline g$,
where $h$ and $g$ are analytic in $\D$. This decomposition is unique if we require $g(0)=0$, as we do throughout (see \cite[Sec.~1.2]{Dur-harm}). The Jacobian of $f$ is $J_f=|h'|^2-|g'|^2$. The dilatation of the mapping $f=h+\overline g$ is given by $\omega=g'/h'$.

\par\smallskip
By a theorem of Lewy
\cite{Lewy}, a univalent harmonic mapping
is either orientation-preserving (if $J_f>0$ in $\D$) or orientation-reversing ($J_f<0$ in $\D$), and in the latter case $\overline f$ is
orientation-preserving. In particular, if $f$ is orientation-preserving, then
$h'$ does not vanish and $\omega=g'/h'$ is an analytic self-map
of $\D$.
\par\smallskip
If $f$ is an orientation-preserving harmonic mapping and $\psi$ is a locally univalent
holomorphic self-map of $\D$, then $f\circ\psi$ is again harmonic and orientation-preserving.
The same holds for $A\circ f$, where $A(w)=aw+b\overline w+c$ is an orientation-preserving
affine harmonic map. Therefore, since affine transformations preserve convexity, if $f=h+\overline g$ is an orientation-preserving convex harmonic mapping, $a=h'(0)$, and $b=g'(0)$,
then
\begin{equation}\label{eq-normalization}
F=\frac{\overline a\,\big(f-f(0)\big)-\overline b\,\overline{\big(f-f(0)\big)}}{|a|^2-|b|^2}
\end{equation}
belongs to the class $K_H^0$ of orientation-preserving convex harmonic mappings $F=H+\overline G$ in $\D$ normalized as in \eqref{eq-normalized}.

\subsection{The harmonic Schwarzian derivative}
\label{ssec-Schwarzianharmonic}

For a locally univalent harmonic mapping $f=h+\overline g$, the
harmonic Schwarzian derivative introduced in \cite{HM} is given by
\begin{equation}\label{eq-def-SP}
S_H(f)=\partial_{zz}\log J_f
-\frac12\big(\partial_z\log J_f \big)^2.
\end{equation}
Since $J_{\overline f}=-J_f$, the harmonic Schwarzian derivative is invariant under conjugation, so we may assume that $f$ is
orientation-preserving. In terms of $h$ and its dilatation $\omega$,
\begin{equation}\label{eq-SP-omega}
S_H(f)=S(h)+\frac{\overline\omega}{1-|\omega|^2}
\left(\frac{h''}{h'}\omega'-\omega''\right)
-\frac32\left(\frac{\overline\omega\,\omega'}{1-|\omega|^2}\right)^2.
\end{equation}
For analytic mappings, \eqref{eq-SP-omega}  reduces to the classical Schwarzian
derivative. We will use the following properties of $S_H$ (see \cite{HM}):
\begin{enumerate}
\item[(i)] \emph{Affine invariance:} For any $a, b, c\in\mathbb C$ with $|a|\ne|b|$, $S_H(af+b\overline f+c)=S_H(f)$;
\item[(ii)] \emph{Chain Rule: }Given a locally univalent analytic function $\varphi$ such that the composition $f\circ\varphi$ is well-defined,  $S_H(f\circ\varphi)
=(S_H(f)\circ\varphi)(\varphi')^2+S(\varphi);$
\item[(iii)] \emph{Value at the origin:} $S_H(f)(0)=S(h)(0)$ whenever $\omega(0)=0$.
\end{enumerate}

\subsection{Reduction to the origin}
The properties of the Schwarzian derivative $S_H$ mentioned above, together with the
compactness of $K_H^0$ (see \cite[Theorem~5.7]{C-SS}), allow us
to reduce the problem of determining the sharp bound for the
Schwarzian norm to an extremal problem in $K_H^0$.

\begin{lem}\label{lem-origin}
We have $\sup_f\|S_H(f)\|=
\max\{\operatorname{Re}S(h)(0):h+\overline g\in K_H^0\},$
where the supremum is taken over all convex harmonic mappings $f$ in the unit disk.
\end{lem}

\begin{pf}
Let $f$ be a convex harmonic mapping in $\D$. Replacing $f$ by $\overline f$ if necessary, we may
assume that $f$ is orientation-preserving. Fix $w\in\D$ and consider the automorphism
$\varphi_w(z)=(z+w)/(1+\overline w z)$, $z\in\D$,  so that $S(\varphi_w)\equiv0$ and
$\varphi_w'(0)=1-|w|^2$. Using the chain rule, we obtain $S_H(f\circ\varphi_w)(0)=(1-|w|^2)^2\,S_H(f)(w).$

\par\smallskip
Since $f\circ\varphi_w$ is convex and
orientation-preserving, we can apply the affine
normalization \eqref{eq-normalization} to obtain a
mapping $F=H+\overline G\in K_H^0$. By the affine invariance of the Schwarzian derivative and bearing in mind that  the dilatation of $F$ fixes the origin, we get $S_H(f\circ\varphi_w)(0)=S_H(F)(0)=S(H)(0).$

\par\smallskip
Finally, for $\theta\in\R$, the rotation
$F_\theta(z)=e^{-i\theta}F(e^{i\theta}z)$ belongs to $K_H^0$. The analytic part of $F_\theta$ is
$H_\theta(z)=e^{-i\theta}H(e^{i\theta}z)$, and $S(H_\theta)(0)=e^{2i\theta}S(H)(0)$. Choosing
$\theta$ such that  $e^{2i\theta}S(H)(0)=|S(H)(0)|$, we get
\[
(1-|w|^2)^2|S_H(f)(w)|=\operatorname{Re}S(H_\theta)(0)\le
\sup\{\operatorname{Re}S(h)(0):h+\overline g\in K_H^0\},
\]
and the supremum is attained because $K_H^0$ is compact. The reverse inequality is clear, since, for
$f=h+\overline g\in K_H^0$, $\operatorname{Re}S(h)(0)\le|S_H(f)(0)|\le\|S_H(f)\|.$
\end{pf}

\par\smallskip
\begin{rk}
Notice that for the rotations used in the proof of Lemma~\ref{lem-origin},
we have $ H_\theta''(0)=e^{i\theta}H''(0)$ and $ \omega_\theta(z)=e^{2i\theta}\omega(e^{i\theta}z).$ Hence,  both $|H''(0)|$ and $|\omega'(0)|$ are preserved under rotations.
Therefore, choosing $\theta$ as above, we see that \eqref{eq-strong}
implies \eqref{eq-consequence}.
The norm estimate \eqref{eq-main} then follows from
Lemma~\ref{lem-origin}.
\end{rk}
\subsection{The functional \texorpdfstring{$\cl$}{L}}
We say that a harmonic function $f=h+\overline g$ is
\emph{normalized} if it satisfies \eqref{eq-normalized}. For any
such function we set
\begin{equation}\label{eq-L}
 \cl(f)=\Re\left(h'''(0)-\frac32\,h''(0)^2\right)
 +\frac12\big(\Re h''(0)\big)^2
 +\frac16\big(\Im h''(0)\big)^2
 +|g''(0)|^2.
\end{equation}
For $f\in K_H^0$, the normalization \eqref{eq-normalized} gives
$\omega'(0)=g''(0)$, so that $\cl(f)$ is precisely the
left-hand side of \eqref{eq-strong}. We have chosen to write
$g''(0)$ in the definition of $\cl$ because it will be more
convenient when considering variations of $f$. 
Notice also that $\cl$ is continuous with respect to locally
uniform convergence, since such convergence of harmonic functions
implies locally uniform convergence of their derivatives.

%%%%%%%%%%%%%%%%%%%%%%%%%%%%%%%%%%%%%%%%%%%%%%%%%%%%%%%%%%%%%%%%%%%%
\section{Polygonal mappings and the three-value case}\label{sec-polygon}

By the continuity of $\cl$, it suffices to establish inequality
\eqref{eq-strong} on a dense subset of $K_H^0$. A standard
approximation argument (see Proposition~\ref{prop-approx} below)
allows us to restrict our attention to normalized harmonic
mappings onto convex polygons, obtained as Poisson integrals
of step functions on the unit circle.

\subsection{Convex boundary data}

As explained in the introduction, our strategy will be to keep
the partition of the unit circle fixed and allow the values of
the step function to vary. To this end, we fix $n\geq3$ points
$\zeta_k=e^{it_k}$ on $\T=\partial\D$, with
$t_0<t_1<\cdots<t_n=t_0+2\pi$, and denote by $I_k$ the open
arc joining $\zeta_{k-1}$ and $\zeta_k$ counterclockwise.
Throughout, the indices are understood modulo $n$.

\par\smallskip
For each $\alpha=(\alpha_1,\ldots,\alpha_n)\in\C^n$, let
$\gamma_\alpha$ be the step function on $\T$ equal to $\alpha_k$
on $I_k$. By the linearity of the Poisson integral,
\begin{equation}\label{eq-Falpha}
F_\alpha=P[\gamma_\alpha]=\sum_{k=1}^n\alpha_k u_k
=h_\alpha+\overline{g_\alpha},
\end{equation}
where
\[
u_k(z)=\frac{1}{2\pi}\int_{t_{k-1}}^{t_k}
\frac{1-|z|^2}{|e^{it}-z|^2}\,dt
\]
is the harmonic measure of $I_k$ at $z$. In particular,
each $u_k$ is positive in $\D$ and $\sum_k u_k=1$.
The correspondence $\alpha\mapsto F_\alpha$ is linear
and one-to-one, since $F_\alpha$ has radial limit $\alpha_k$
at every point of $I_k$.

\par\smallskip
We are interested in choosing $\alpha_1,\ldots,\alpha_n$ so that the function
$F_\alpha$ in \eqref{eq-Falpha} maps $\D$ univalently onto a convex polygon.
In view of the displacements that we will consider later, it is
convenient to allow consecutive values to coincide and some of
the points $\alpha_k$ to lie in the interior of a side of the
polygon.

\par\smallskip
More precisely, let $\Pi(\alpha)$ denote the convex hull of
$\alpha_1,\ldots,\alpha_n$. We say that the data $\alpha$ are
\emph{convex} if $\Pi(\alpha)$ has nonempty interior and the
points $\alpha_1,\ldots,\alpha_n$ lie on its boundary in
counterclockwise order, going around $\partial\Pi(\a)$ exactly once.
Repeated consecutive values are allowed.
To distinguish the vertices of the polygon from the other
boundary values, we will refer to the vertices of $\Pi(\alpha)$ as
\emph{corners} and to those points $\alpha_k$ lying in the
relative interior of a side as \emph{flat points}. Note that
if two consecutive values coincide, the corresponding arcs
can be joined without changing $F_\alpha$.

\par\smallskip
The following lemma is a particular case of Choquet's extension
of the Rad\'o--Kneser theorem to discontinuous boundary data
(see \cite[p.~34]{Dur-harm}). Since flat points and repeated
values will play an important role in our arguments, we include
a proof for the sake of completeness.

\begin{lem}\label{lem-RKC}
If $\alpha$ is convex, then the function $F_\alpha$ in \eqref{eq-Falpha} maps $\D$ univalently onto
the interior of $\Pi(\alpha)$ and preserves the orientation.
\end{lem}

\begin{proof}

By \eqref{eq-Falpha}, each point $F_\alpha(z)$,
$z\in\D$, is a convex combination of the points
$\alpha_1,\ldots,\alpha_n$ with strictly positive
coefficients. Hence $F_\alpha(\D)$ is contained in
the interior of $\Pi(\alpha)$.

\par\smallskip
We first show that the Jacobian of $F_\alpha$ never vanishes
in $\D$, so that $F_\alpha$ is locally univalent.
To do so, suppose on the contrary that $J_{F_\alpha}$ vanishes
at some point $w\in\D$. By composing $F_\alpha$ with a
suitable automorphism of $\D$, which changes the
arcs but not the cyclic order of the boundary values,
we may assume that $w=0$. Thus,
$J_{F_\alpha}(0)=0$ and therefore the vectors
$(F_\alpha)_x(0)$ and $(F_\alpha)_y(0)$
are linearly dependent over $\R$. Choosing a unit
vector $e^{i\theta}=(\cos\theta,\sin\theta)$ perpendicular
to both $(F_\alpha)_x(0)$ and $(F_\alpha)_y(0)$, we see that the real-valued harmonic function
\[
 v(z)=\Re\left\{e^{-i\theta}
       (F_\alpha(z)-F_\alpha(0))\right\}
\]
vanishes at $z=0$ and has a critical point at the origin. 
\par\smallskip
Consider the line through $F_\alpha(0)$ perpendicular
to $e^{i\theta}$. Since $F_\alpha(0)$ lies in the
interior of the convex polygon $\Pi(\alpha)$, this
line meets $\partial\Pi(\a)$ at exactly two points,
dividing the boundary of $\Pi(\a)$ into two arcs lying on opposite sides
of the line.  As the values of $\gamma_\alpha$ go once around the
boundary of the polygon in counterclockwise order, the
values lying in each of the two open half-planes determined
by the line occur consecutively. Hence $\T$ can be divided
into two arcs on one of which the boundary values of $v$
are nonnegative and on the other, nonpositive.
Thus, after applying a suitable rotation, we may assume that, for some $0<\beta<\pi$, $v(e^{it})\geq0$, if $|t|<\beta$ while $v(e^{it})\leq0$ if $\beta<|t|<\pi$.

\par\smallskip
Since $v(0)=0$, the Poisson integral formula for $v$ gives
\begin{equation}\label{eq-v(0)}
 \int_{-\pi}^{\pi}v(e^{it})\,dt=0.
\end{equation}
Differentiating the same formula, evaluating at the origin, and using \eqref{eq-v(0)}, we obtain
\begin{align*}
 2\pi\Re\{v_z(0)\}
 &=\int_{-\pi}^{\pi}v(e^{it})\cos t\,dt
 =\int_{-\pi}^{\pi}v(e^{it})
                  (\cos t-\cos\beta)\,dt.
\end{align*}
By our choice of $\beta$, the integrand is
nonnegative and, since the points $\alpha_k$ are
not all collinear, it is strictly positive on
some arc of $\T$. Thus $\Re\{v_z(0)\}>0$,
contrary to the assumption that $v$ has a
critical point at the origin.

\par\smallskip
It remains to establish global univalence and to show
that $F_\alpha$ preserves orientation. Joining the arcs
corresponding to equal boundary values, 
we may assume that the points $\alpha_k$ are distinct.
Fix a point $w$ in the interior of $\Pi(\alpha)$.
As shown by Sheil-Small~\cite[Pf.~of~Thm.~5]{SS},
the winding number of the curve $F_\alpha(re^{it})$,
$0\leq t\leq2\pi$, about $w$ coincides, for $r$ sufficiently
close to $1$, with that of the positively oriented boundary
of $\Pi(\alpha)$ and is therefore equal to one.

\par\smallskip
Since the Jacobian of $F_\alpha$ never vanishes, it
has constant sign in $\D$. On the other hand, if $N_r(w)$ denotes the
number of preimages of $w$ in $|z|<r$, the argument
principle for harmonic mappings (see \cite[p.~11]{Dur-harm})
gives $1=\operatorname{sgn}(J_{F_\alpha})\,N_r(w)$
for all $r$ sufficiently close to $1$. Thus
$J_{F_\alpha}>0$ in $\D$ and $N_r(w)=1$.
It follows that $w$ has exactly one preimage in $\D$.
Since $w$ was arbitrary, we conclude that $F_\alpha$
maps $\D$ univalently onto the interior of $\Pi(\alpha)$
and preserves orientation, which ends the proof.
\end{proof}

\subsection{Approximation by polygonal mappings}

We call a normalized harmonic mapping
$F_\alpha=P[\gamma_\alpha]$ a \emph{polygonal mapping}
if $\gamma_\alpha$ is a step function with convex boundary
data, as defined above.

\par\smallskip
By Lemma~\ref{lem-RKC}, every polygonal mapping belongs
to $K_H^0$. Moreover, the affine normalization
\eqref{eq-normalization} of any $F_\alpha$ with convex
boundary data is a polygonal mapping, since the affine
map preserves convexity and orientation and commutes
with the Poisson integral.

\par\smallskip
The following density result is a standard consequence
of the approximation theorem for harmonic mappings.
It will allow us to restrict the proof of
\eqref{eq-strong} to polygonal mappings. We include
a short proof for the sake of completeness.

\begin{prop}\label{prop-approx}
Every $f\in K_H^0$ is a locally uniform limit of polygonal mappings
$f_j$. In particular, for the functional $\cl$ given by \eqref{eq-L}, we have $\cl(f_j)\to\cl(f)$.
\end{prop}

\begin{proof}
The approximation theorem \cite[Sec.~2.6]{Dur-harm},
applied to an exhaustion of $f(\D)$ by bounded smooth
strictly convex domains containing the origin, gives orientation-preserving harmonic
mappings $F_j$ in $\D$ onto such domains which extend
homeomorphically to $\overline\D$ and converge locally
uniformly to $f$. We can then write $F_j=P[\gamma_j^0]$,
where $\gamma_j^0$ is the corresponding boundary homeomorphism.

\par\smallskip
We now approximate $\gamma_j^0$ uniformly by step
functions $\gamma_j$, taking the value of $\gamma_j^0$ at an interior
point of each arc of a sufficiently fine
partition of $\T$, so that the approximation errors
tend to zero as $j\to\infty$. 
Since $F_j(\D)$ is strictly convex, the values of
$\gamma_j$ are the vertices of a convex polygon,
listed in counterclockwise order. Hence, by Lemma~\ref{lem-RKC},
the Poisson integrals $P[\gamma_j]$ are orientation-preserving
convex harmonic mappings and converge locally uniformly to $f$.

\par\smallskip
To obtain the normalization required in the definition of polygonal mappings, it suffices to note that, since $f$ is normalized itself, the affine maps as in \eqref{eq-normalization} applied to
normalize $P[\gamma_j]$ tend to the identity.
Hence the resulting normalized polygonal mappings $f_j$
still converge locally uniformly to $f$.
The last assertion follows from the continuity of $\cl$.
\end{proof}

\subsection{Three distinct boundary values}\label{ssec-three}
To finish this section, and before studying the effect of
varying the boundary data, we consider the functional
$\cl$ defined in \eqref{eq-L} in the simplest possible case.

\begin{lem}\label{lem-three}
If $F_\alpha$ is a polygonal mapping and the step function
$\gamma_\alpha$ takes exactly three distinct values on the arcs of
the partition, then $\cl(F_\alpha)<4$.
\end{lem}

\begin{proof}

Equal values occur consecutively in the cyclic order. Joining the
corresponding arcs, we may therefore assume that $n=3$. 
\par\smallskip
Let us write $F_\alpha=h+\overline g$.  Differentiation of \eqref{eq-Falpha} gives
(see \cite[pp.~63--64]{Dur-harm})
\begin{equation}\label{eq-poles}
 h'(z)=\sum_{k=1}^n\frac{c_k}{z-\zeta_k},
 \qquad
 g'(z)=-\sum_{k=1}^n
 \frac{\overline{c_k}}{z-\zeta_k},
 \qquad
 c_k=\frac{\alpha_k-\alpha_{k+1}}{2\pi i}.
\end{equation}
In our case, $n=3$. Clearly, $\sum_k c_k=0$. Since $|\zeta_k|=1$, the condition
$g'(0)=0$ gives $\sum_k c_k\zeta_k=0$ as well. 
Writing $h'$ over the common denominator
$\prod_{k=1}^3(z-\zeta_k)$, we see that the coefficients
of $z^2$ and $z$ in the numerator are, respectively,
\[
 \sum_k c_k\qquad\text{and}\qquad
 \sum_k c_k\zeta_k-
 \left(\sum_k c_k\right)\left(\sum_k\zeta_k\right).
\]
Both coefficients vanish, so the numerator is constant and, using that $h'(0)=1$, we obtain
\begin{equation}\label{eq-h'}
h'(z)=\prod_{k=1}^3\frac{1}{1-\overline{\zeta_k}z}.
\end{equation}
Logarithmic differentiation easily gives
\[
h''(0)=\sum_{k=1}^3\overline{\zeta_k},\qquad
 S(h)(0)=\sum_{k=1}^3\overline{\zeta_k}^{\,2}
 -\frac12\left(\sum_{k=1}^3\overline{\zeta_k}\right)^2.
\]

On the other hand, by a theorem of
Sheil-Small~\cite[Theorem~8]{SS}, the dilatation
$\omega$ of $F_\alpha$ is a Blaschke product
of degree one. Since $\omega(0)=0$, we have
$|g''(0)|=|\omega'(0)|=1$.

\par\smallskip
Let us write $y_k=\Im\overline{\zeta_k}$. Since
$\Re(\overline{\zeta_k}^{\,2})=1-2y_k^2$ and
$\Im h''(0)=\sum_{k=1}^3 y_k$, substitution into
\eqref{eq-L} gives
\begin{equation}\label{eq-three-equality}
 \cl(F_\alpha)
 -\frac23\bigl(\Im h''(0)\bigr)^2
 =4-2\sum_{k=1}^3 y_k^2.
\end{equation}
Using the identity
\[
 3\sum_{k=1}^3 y_k^2
 -\left(\sum_{k=1}^3 y_k\right)^2
 =\sum_{1\leq j<k\leq3}(y_j-y_k)^2,
\]
we obtain
\[
 \cl(F_\alpha)
 =4-\frac23\sum_{1\leq j<k\leq3}(y_j-y_k)^2.
\]
The three numbers $y_k$ cannot all be equal, since a horizontal
line meets $\T$ in at most two points. Hence $\cl(F_\alpha)<4$,
as desired.
\end{proof}

\begin{rk}
The coefficient $1/6$ in both \eqref{eq-strong}
and \eqref{eq-consequence} is sharp.
Indeed, consider the mapping $f=h+\overline g$
in $K_H^0$ given by
\[
 h'(z)=\frac{1}{(1-iz)^3},\qquad
 g'(z)=\frac{iz}{(1-iz)^3}.
\]
This mapping is a rotation of the classical
harmonic half-plane mapping.
A straightforward calculation gives $h''(0)=3i,$ $S(h)(0)=\frac32$, and $|\omega'(0)|=1.$
Thus, if we replace $1/6$ by $c$ in either
\eqref{eq-strong} or \eqref{eq-consequence},
the corresponding left-hand side equals $5/2+9c$,
which is greater than $4$ whenever $c>1/6$.
\end{rk}

\par\smallskip
In view of Lemma~\ref{lem-three}, our task is now to show
that, for a fixed partition of $\T$, the maximum of
$\cl$ among polygonal mappings is attained when the
boundary function takes exactly three distinct values.
Notice that a reduction to triangular images would not
suffice. Indeed, as we see from the representation
\eqref{eq-poles}, each jump of the boundary function
gives rise to a simple pole of $h'$. The presence of
even one flat point on a side of the triangle would
thus give at least four poles of $h'$, and the preceding
calculation in the proof of Lemma~\ref{lem-three} would no longer apply.
The key to the desired reduction lies in the behavior
of $\cl$ under parallel displacements of the boundary
values, which we study in the next section.
%%%%%%%%%%%%%%%%%%%%%%%%%%%%%%%%%%%%%%%%%%%%%%%%%%%%%%%%%%%%%%%%%%%%
%%%%%%%%%%%%%%%%%%%%%%%%%%%%%%%%%%%%%%%%%%%%%%%%%%%%%%%%%%%%%%%%%%%%
\section{Parallel displacements and extremal data}
\label{sec-sliding}

Fix a partition $I_1,\ldots,I_n$ of $\T$, let
$|I_k|=t_k-t_{k-1}$ denote the length of the arc $I_k$,
and recall that, for
$\alpha=(\alpha_1,\ldots,\alpha_n)\in\C^n$, the mapping
$F_\alpha$ in \eqref{eq-Falpha} is the Poisson integral of
the step function taking the value $\alpha_k$ on $I_k$.
Consider the set
\begin{equation}\label{eq-set A}
 \ca=\{\alpha\in\C^n:\alpha\text{ is convex and }
 F_\alpha\text{ is normalized}\}.
\end{equation}
Note that $\ca$ is nonempty, since any convex boundary
data can be affinely normalized without changing the
partition. Our aim is to maximize $\cl(F_\alpha)$ on $\ca$.
We first show that this extremal problem has a solution, a fact which follows from the next lemma.

\begin{lem}\label{lem-compact}
The set $\ca$ in \eqref{eq-set A} is compact.
\end{lem}

\begin{proof}
We first show that $\ca$ is bounded. 
Let $\|\alpha\|$ denote the Euclidean norm of
$\alpha\in\C^n$. Since the correspondence
$\alpha\mapsto F_\alpha$ is linear and one-to-one,
the expression
\[
 \|\alpha\|_*=\max_{|z|\leq1/2}|F_\alpha(z)|
\]
defines a norm on $\C^n$. Indeed, if $\|\alpha\|_*=0$, then $F_\alpha$
vanishes identically in $\D$, and hence
$\alpha=0$.
Since $F_\alpha\in K_H^0$ for every $\alpha\in\ca$,
the compactness of $K_H^0$ implies that $\ca$ is
bounded with respect to $\|\cdot\|_*$ and hence,
by the equivalence of norms on $\C^n$, with respect
to the Euclidean norm.

\par\smallskip
We now show that $\ca$ is closed, which will complete the
proof. Let $\alpha^{(j)}\in\ca$ converge to
$\alpha\in\C^n$.
By \eqref{eq-Falpha}, the mappings $F_{\alpha^{(j)}}$
converge locally uniformly to $F_\alpha$.
Since $K_H^0$ is compact and hence closed, we have
$F_\alpha\in K_H^0$. In particular, $F_\alpha$ maps
$\D$ homeomorphically onto a convex domain
$\Omega=F_\alpha(\D)$ containing the origin.

\par\smallskip
Since $F_\alpha$ is a homeomorphism onto $\Omega$,
its radial limits $\alpha_k$ must lie on
$\partial\Omega$.
The convexity of $\Omega$ gives
$\Pi(\alpha)\subset\overline\Omega$, while the reverse
inclusion follows from \eqref{eq-Falpha}. Hence
$\overline\Omega=\Pi(\alpha)$.

\par\smallskip
It remains to check the cyclic order of the points
$\alpha_k$. Since $\alpha_k\in\partial\Omega$ and
$0\in\Omega$, none of the points $\alpha_k$ is zero.
Recall that the origin also lies in the interior of
each polygon $\Pi(\alpha^{(j)})$. Hence every ray
from the origin meets its boundary in exactly one
point, so the cyclic order of the boundary points
is determined by their arguments. For each $j$,
we can therefore choose arguments $\theta_k^{(j)}$
of $\alpha_k^{(j)}$ satisfying
$0\leq\theta_1^{(j)}<2\pi$ and
\[
 \theta_1^{(j)}\leq\theta_2^{(j)}\leq\cdots
 \leq\theta_n^{(j)}\leq\theta_1^{(j)}+2\pi.
\]
Since all these arguments belong to $[0,4\pi]$,
we may pass to a subsequence and obtain in the limit
arguments of the points $\alpha_k$ satisfying
the same ordering inequalities. Hence $\alpha$
is convex and belongs to $\ca$.
\end{proof}

\subsection{Parallel displacements}

Given $\alpha\in\ca$ and $v\in\T$, we allow each
$\alpha_k$ to move along the line through $\alpha_k$
parallel to $v$, possibly at different speeds and
in opposite directions. More precisely, given
$s=(s_1,\ldots,s_n)\in\R^n$, we consider the
boundary data
\[
 \alpha(t)=\alpha+tvs,\qquad t\in\R.
\]
Since the partition remains fixed, it follows from
\eqref{eq-Falpha} that
\begin{equation}\label{eq-slide}
 F_{\alpha(t)}=F_\alpha+tvU,\quad \text{where}\quad
 U=\sum_{k=1}^n s_k u_k.
\end{equation}
Notice that $U$ is a real-valued harmonic function.

\begin{lem}\label{lem-normalization}
The mappings $F_{\alpha(t)}$ are normalized for every
$t\in\R$ if and only if
\begin{equation}\label{eq-constraints}
 \sum_{k=1}^n s_k |I_k|=0\qquad\text{and}\qquad
 \sum_{k=1}^n s_k\,\partial_z u_k(0)=0.
\end{equation}
\end{lem}

\begin{proof}
Since $F_\alpha$ is normalized, it follows from
\eqref{eq-slide} that the normalization is preserved
if and only if
\[
 U(0)=\partial_z U(0)=\partial_{\overline z}U(0)=0.
\]
Bearing in mind that $U$ is real-valued, we have
$\partial_{\overline z}U=\overline{\partial_z U}$.
The normalization is therefore preserved if and only if
$U(0)=\partial_z U(0)=0$.
Since $u_k(0)=|I_k|/(2\pi)$, these two conditions
are precisely those in \eqref{eq-constraints}.
\end{proof}

\par\smallskip
Note that the conditions in  \eqref{eq-constraints} amount to the following
three real homogeneous linear equations in
$s_1,\ldots,s_n$:
\begin{equation}\label{eq-system-s}
 \sum_{k=1}^n s_k|I_k|=0,\qquad
 \sum_{k=1}^n s_k\Re\{\partial_z u_k(0)\}=0,\qquad
 \sum_{k=1}^n s_k\Im\{\partial_z u_k(0)\}=0.
\end{equation}
Notice that these equations are independent of the direction
$v$ of the displacements.

\par\smallskip
We now establish the convexity of $\cl$ under parallel
displacements preserving the normalization.

\begin{lem}\label{lem-convexity}
Let $f=h+\overline g$ be a normalized harmonic function
in $\D$ and let $U$ be a real-valued harmonic function
in the unit disk with $U(0)=\partial_z U(0)=0$.
For any $v\in\T$, the function
$t\longmapsto\cl(f+tvU)$, $t\in\R$, is convex.
\end{lem}

\begin{proof}
Since $U$ is harmonic in the simply connected domain
$\D$ and $U(0)=0$, we can write $U=q+\overline q$,
for some analytic function $q$ in the unit disk with
$q(0)=0$.
Using that $U_z(0)=0$, we obtain $q'(0)=0$.

\par\smallskip
Let $f_t=f+tvU=h_t+\overline{g_t}$, where
$h_t=h+tvq$ and $g_t=g+t\overline v q$.
Then, since $f$ is normalized, so is $f_t$ for all
$t\in\R$. Moreover, since $|v|=1$, we have
\[
 h_t-v^2g_t=h-v^2g.
\]
Thus, as announced in the introduction, these variations
preserve the analytic shear $h-v^2g$.
In particular, the changes in the second derivatives
of the analytic and co-analytic parts have the same
modulus. More precisely, if $a=vq''(0)$, we have
\[
 h_t''(0)=h''(0)+ta,\quad
 g_t''(0)=g''(0)+t\overline v^{\,2}a,\quad
 \text{and}\quad h_t'''(0)=h'''(0)+tvq'''(0)
\]
and therefore, it follows from \eqref{eq-L} that $\cl(f_t)$ is a
polynomial in $t$ of degree at most two.
Hence, in order to prove that $\cl(f_t)$ is convex
as a function of $t$, it suffices to check that the
coefficient of $t^2$ is nonnegative.
A straightforward calculation shows that this
coefficient equals
\begin{equation}\label{eq-importance}
 -\frac32\Re(a^2)+\frac12(\Re a)^2
 +\frac16(\Im a)^2+|a|^2
 =\frac83(\Im a)^2\geq0,
\end{equation}
which proves the lemma.
\end{proof}

\begin{rk}
From the proof of Lemma~\ref{lem-convexity}, we can see why the term $|\omega'(0)|^2$ was included
in \eqref{eq-strong}. Indeed, without the term $|g''(0)|^2$ in
\eqref{eq-L}, the coefficient of $t^2$ computed in the
proof of Lemma~\ref{lem-convexity} would be
\[
 -(\Re a)^2+\frac53(\Im a)^2,
\]
which is negative for real $a\ne0$.
The term $|g''(0)|^2$ compensates precisely for the negative
contribution involving $\Re a$.
\end{rk}

\subsection{Choice of extremal data}

We will see below that whenever $\gamma_\alpha$
takes more than three distinct values, we can apply a nontrivial parallel displacement in both
directions preserving convexity and normalization.
Thus, to ensure that the maximum of $\cl(F_\alpha)$
on $\ca$ is attained by data with exactly three
distinct values, it suffices to choose a maximizer
for which no such displacement is possible.
Since the convexity established in
Lemma~\ref{lem-convexity} is not necessarily strict,
we take advantage of the strict convexity of
$\|\alpha\|^2$ to make this choice. Notice that we do not need the set $\ca$
itself to be convex.

\begin{prop}\label{prop-extremal}
Among the maximizers of $\cl(F_\alpha)$ on $\ca$,
let $\alpha^*$ be one of maximal norm.
Then, for any $v\in\T$ and $s\in\R^n$, the conditions
\begin{equation}\label{eq-both}
 \alpha^*+vs\in\ca\qquad\text{and}\qquad
 \alpha^*-vs\in\ca
\end{equation}
imply that $s=0$.
\end{prop}

\begin{proof}
By the continuity of $\cl$ and the compactness of
$\ca$, the set of maximizers of $\cl(F_\alpha)$
on $\ca$ is nonempty and compact. Hence a maximizer
$\alpha^*$ of maximal norm exists.

\par\smallskip
Suppose that \eqref{eq-both} holds and write
$\alpha^\pm=\alpha^*\pm vs$.
Since both $F_{\alpha^*}$ and $F_{\alpha^+}$ are
normalized, it follows from \eqref{eq-slide} that
$U(0)=\partial_z U(0)=0$.
Thus Lemma~\ref{lem-convexity} gives
\begin{equation}\label{eq-convexityFalpha}
 \cl(F_{\alpha^*})\leq
 \frac{\cl(F_{\alpha^+})+\cl(F_{\alpha^-})}{2}.
\end{equation}
By the maximality of $\alpha^*$, both $\alpha^+$
and $\alpha^-$ are themselves maximizers.
Hence, by our choice of $\alpha^*$,
\[
\|\alpha^*\|^2+\sum_{k=1}^n s_k^2=\frac{\|\alpha^+\|^2+\|\alpha^-\|^2}{2}
\leq \|\alpha^*\|^2.
\]
This forces $\sum_{k=1}^n s_k^2=0$, and hence $s=0$.
\end{proof}

We are now ready to show that 
the maximum of $\cl(F_\alpha)$ on $\ca$ is attained
by data with exactly three distinct values.

\begin{prop}\label{prop-three}
For every fixed partition of $\T$ into $n\geq3$ arcs,
the maximum of $\cl(F_\alpha)$ on $\ca$ is attained
by data with exactly three distinct values.
\end{prop}

\begin{proof}
Let $\alpha^*$ be a maximizer of maximal norm as in
Proposition~\ref{prop-extremal}.
Since $\Pi(\alpha^*)$ has nonempty interior,
the data $\alpha^*$ contain at least three distinct
values. Suppose that there are more than three. Under this assumption, we will find a direction $v\in\T$ and a nonzero
vector $s\in\R^n$ such that the data
$\alpha(t)=\alpha^*+tvs$ belong to $\ca$ for
sufficiently small $|t|$, contradicting
Proposition~\ref{prop-extremal}.

\par\smallskip
We consider only displacements for which coincident
boundary values remain coincident. Thus, for each distinct
boundary value $P\in\{\alpha_1^*,\ldots,\alpha_n^*\}$,
we choose a real parameter $s_P$ and set $s_k=s_P$ whenever
$\alpha_k^*=P$. The displaced position of $P$ is then $ P(t)=P+tv\,s_P.$

\par\smallskip
To decide which of the parameters $s_P$ can be
chosen independently, we first consider the flat
points of $\Pi(\alpha^*)$.
An arbitrary displacement of a flat point may take
it off the corresponding side of the polygon.
However, if $B$ is a flat point on a side with
endpoints $A$ and $C$, we can write
$B=(1-\lambda)A+\lambda C$, with $0<\lambda<1$.

\par\smallskip
Once the parameters $s_A$ and $s_C$ have been chosen,
we can keep the relative position of $B$ on the
side by setting
\begin{equation}\label{eq-interpolation}
 s_B=(1-\lambda)s_A+\lambda s_C.
\end{equation}
Indeed, with this choice of $s_B$ we have
\[
 B(t)=B+tv\,s_B=(1-\lambda)(A+tv\,s_A)+\lambda(C+tv\,s_C)=(1-\lambda)A(t)+\lambda C(t).
\]
Hence, as long as $A(t)$ and $C(t)$ remain distinct,
the point $B(t)$ lies on the segment joining them
and occupies the same relative position as $B$
on the original side.
If there are several flat points on the side $AC$,
each of them can be displaced in the same manner,
so that their relative positions and their order
on the side are preserved.

\par\smallskip
Notice that condition \eqref{eq-interpolation}
determines $s_B$ in terms of $s_A$ and $s_C$,
so that $s_B$ is no longer a free parameter.
Our aim is to have enough freedom in the choice
of the displacements to preserve the normalization
without taking all the parameters to be zero.
Since the normalization imposes only the three
homogeneous linear equations in \eqref{eq-system-s},
it suffices to have at least four independent real
parameters at our disposal. With this in mind,
we distinguish two cases according to the number
of corners of $\Pi(\alpha^*)$
(see Figure~\ref{fig-sliding}).

\begin{figure}[H]
\centering
\begin{tikzpicture}[
    x=1.76cm,y=1.76cm,font=\small,
    original/.style={
        line width=.8pt,line join=round},
    moved/.style={
        densely dashed,black!65,
        line width=.55pt,line join=round},
    motion/.style={
        ->,>=stealth,line width=.6pt,
        shorten <=1.8pt,shorten >=1.4pt}
    ]

%------------------------------------------------
% Case (a): Four corners
%------------------------------------------------

\begin{scope}

  \coordinate (A1) at (-1,0);
  \coordinate (A2) at (0,-1);
  \coordinate (A3) at (1,0);
  \coordinate (A4) at (0,1);

  % Displaced corners
  \foreach \P/\dx in {
      A1/.33,A2/-.33,A3/.33,A4/-.33}{
      \path (\P) ++(\dx,0) coordinate (\P p);
  }

  % Original and displaced polygons
  \draw[moved] 
      (A1p)--(A2p)--(A3p)--(A4p)--cycle;
  \draw[original] 
      (A1)--(A2)--(A3)--(A4)--cycle;

  % Displacements and points
  \foreach \P in {A1,A2,A3,A4}{
      \draw[motion] (\P)--(\P p);
      \fill[black!65] (\P p) circle (1.15pt);
      \fill (\P) circle (1.65pt);
  }

  % Labels
  \node[left=2pt]  at (A1) {$A_1$};
  \node[below=2pt] at (A2) {$A_2$};
  \node[above right=3pt] at (A3) {$A_3$};
  \node[above=2pt] at (A4) {$A_4$};

  \node at (0,-1.62) {(a)};

\end{scope}

%------------------------------------------------
% Case (b): Three corners and a flat point
%------------------------------------------------

\begin{scope}[shift={(3.54,0)}]

  \coordinate (A) at (-1,-1);
  \coordinate (B) at (0,-1);
  \coordinate (C) at (1,-1);
  \coordinate (D) at (0,1);

  % Displaced boundary points
  \foreach \P/\dx in {
      A/.33,B/-.33,C/.33,D/-.33}{
      \path (\P) ++(\dx,0) coordinate (\P p);
  }

  % Original and displaced triangles
  \draw[moved] 
      (Ap)--(Cp)--(Dp)--cycle;
  \draw[original] 
      (A)--(C)--(D)--cycle;

  % Displacements and corners
  \foreach \P in {A,B,C,D}{
      \draw[motion] (\P)--(\P p);
  }

  \foreach \P in {A,C,D}{
      \fill[black!65] (\P p) circle (1.15pt);
      \fill (\P) circle (1.65pt);
  }

  % Flat point and its displaced position
  \draw[fill=white,line width=.7pt]
      (B) circle (2pt);
  \draw[fill=white,black!65,line width=.55pt]
      (Bp) circle (1.7pt);

  % Labels
  \node[left=2pt]  at (A) {$A$};
  \node[below=2pt] at (B) {$B$};
  \node[below=2pt] at (C) {$C$};
  \node[above=2pt] at (D) {$D$};

  \node at (0,-1.62) {(b)};

\end{scope}

\end{tikzpicture}
\caption{Parallel displacements in the two cases of
Proposition~\ref{prop-three}.
In (a), the four corners $A_1,A_2,A_3,A_4$ can be
displaced independently along parallel lines.
In (b), choosing the direction of the displacements
parallel to the side $AC$ allows the flat point $B$
to move independently of the three corners.
Dashed lines indicate the displaced polygons.}
\label{fig-sliding}
\end{figure}
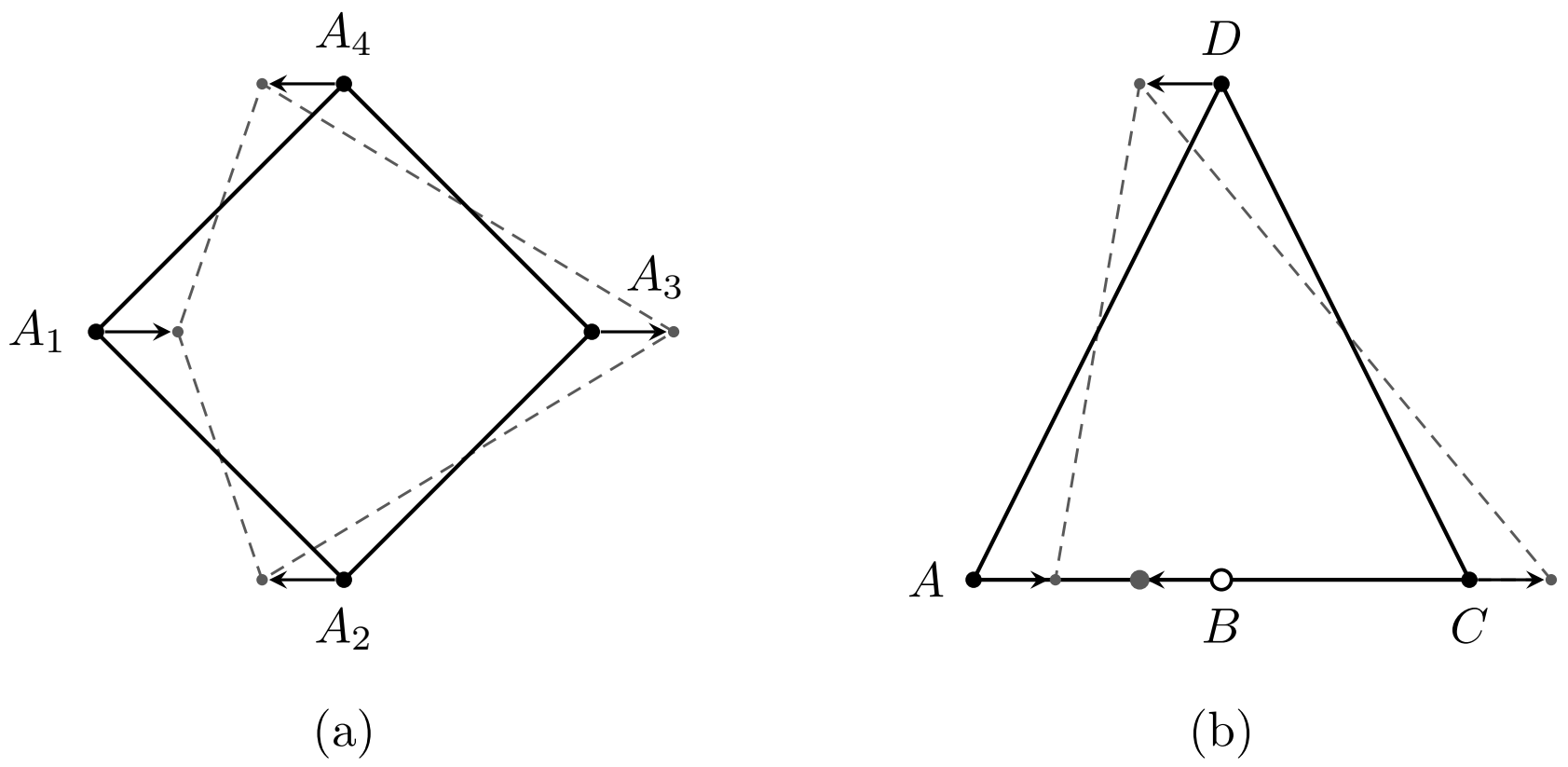

\par\smallskip
\noindent\emph{Case 1. The polygon $\Pi(\alpha^*)$
has at least four corners.}
Let $A_1,\ldots,A_m$, $m\geq4$, be the corners
of $\Pi(\alpha^*)$ listed in counterclockwise order,
with $A_{m+1}=A_1$.
Fix any $v\in\T$. We can choose the $m$ real parameters
$s_{A_1},\ldots,s_{A_m}$ independently and determine
the parameter $s_B$ corresponding to each flat
point $B$ by means of \eqref{eq-interpolation}.

\par\smallskip
We first verify that the displaced corners
still form a convex polygon in the original order.
Since the corners are listed in counterclockwise
order, for each oriented side joining $A_j$ to
$A_{j+1}$ all the remaining corners lie strictly
to the left of the line containing that side.
That is,
\[
 \Im\left\{\overline{(A_{j+1}-A_j)}(A_\ell-A_j)\right\}>0
\]
whenever $\ell\ne j,j+1$, with the indices understood
modulo $m$.
Indeed, the imaginary part of the product above
is the determinant of the two vectors
$A_{j+1}-A_j$ and $A_\ell-A_j$.

\par\smallskip
For any fixed choice of the parameters
$s_{A_1},\ldots,s_{A_m}$, the quantities
\[
 \Im\left\{\overline{(A_{j+1}(t)-A_j(t))}(A_\ell(t)-A_j(t))\right\}
\]
depend continuously on $t$ and are strictly positive
at $t=0$. Therefore, they remain positive
for sufficiently small
$|t|$. Thus $A_1(t),\ldots,A_m(t)$ are the corners
of a convex polygon in counterclockwise order.
Since the flat points retain their relative
positions on the corresponding sides, the data
$\alpha(t)$ are convex for sufficiently small $|t|$.

\par\smallskip
\noindent\emph{Case 2. The polygon $\Pi(\alpha^*)$
is a triangle.}
Since we are assuming that $\alpha^*$ has more than
three distinct values, there is at least one flat
point $B$, say on the side with endpoints $A$ and $C$.
Denote by $D$ the third corner of the triangle
and label the endpoints of the side so that
$A,C,D$ are listed in counterclockwise order.

\par\smallskip
If we proceeded as in Case~1, choosing the parameters
corresponding to the corners independently and
determining the remaining parameters by means of
\eqref{eq-interpolation}, we would have only three
free parameters, namely $s_A$, $s_C$, and $s_D$.
To obtain a fourth free parameter, we choose the
direction of the displacements to be parallel to
the side containing $B$, that is,
\[
 v=\frac{C-A}{|C-A|}.
\]
With this choice of $v$, the points $A(t)$, $B(t)$,
and $C(t)$ remain on the line through $A$ and $C$,
even if $s_B$ does not satisfy
\eqref{eq-interpolation}.
We can therefore allow $B$ to move independently
of $A$ and $C$.
We choose the four real parameters $s_A$, $s_C$,
$s_D$, and $s_B$ independently and determine
the parameter corresponding to every flat point
other than $B$ by means of \eqref{eq-interpolation}.

\par\smallskip
As before, since $ \Im\left\{\overline{(C-A)}(D-A)\right\}>0,$ by continuity, it follows that $A(t)$, $C(t)$, and $D(t)$ are the vertices
of a nondegenerate triangle, listed in
counterclockwise order, for sufficiently small $|t|$.  Moreover, all the distinct
boundary values on the side $AC$ move along the
same line and, by continuity, retain their order.
The flat points on the other two sides retain
their relative positions by \eqref{eq-interpolation}.
Hence the data $\alpha(t)$ are convex for
sufficiently small $|t|$.

\par\smallskip
In either case, we have constructed displacements
depending on at least four independent real
parameters, in terms of which the components of
$s$ are expressed linearly.
The three homogeneous linear equations in
\eqref{eq-system-s} therefore admit a nonzero
solution. By Lemma~\ref{lem-normalization}, the
corresponding mappings $F_{\alpha(t)}$ are
normalized for every $t\in\R$.

\par\smallskip
Therefore, for some sufficiently small
$\varepsilon>0$, both
$\alpha^*+\varepsilon vs$ and
$\alpha^*-\varepsilon vs$ belong to $\ca$.
Proposition~\ref{prop-extremal} then gives
$\varepsilon s=0$ and hence $s=0$,
a contradiction.
\end{proof}

%%%%%%%%%%%%%%%%%%%%%%%%%%%%%%%%%%%%%%%%%%%%%%%%%%%%%%%%%%%%%%%%%%%%

%%%%%%%%%%%%%%%%%%%%%%%%%%%%%%%%%%%%%%%%%%%%%%%%%%%%%%%%%%%%%%%%%%%%
\section{Proof of the main theorems}
\label{sec-reduction}

We are now ready to complete the proofs of
Theorems~\ref{thm-main} and~\ref{thm-strong}.

\begin{proof}[Proof of Theorem~\ref{thm-strong}
and of \eqref{eq-main}]
By Proposition~\ref{prop-three} and
Lemma~\ref{lem-three}, we have $\cl(F_\alpha)<4$
for every polygonal mapping $F_\alpha$.
Since polygonal mappings are dense in $K_H^0$
by Proposition~\ref{prop-approx} and $\cl$ is
continuous, we obtain that, for all $f\in K_H^0,$ $ \cl(f)\leq4,$
which is precisely \eqref{eq-strong}.
As observed in Section~\ref{sec-normalization},
this inequality implies \eqref{eq-consequence}
and, by Lemma~\ref{lem-origin}, the norm estimate
\eqref{eq-main}.

\par\smallskip
The sharpness of the constant $4$ in
\eqref{eq-main} follows from the example given
in \eqref{eq-strip}.
\end{proof}

\begin{proof}[Completion of the proof of Theorem~\ref{thm-main}]
By the chain rule and the affine invariance of the
harmonic Schwarzian derivative, arguing as in the
proof of Lemma~\ref{lem-origin}, we may assume that
$z_0=0$, $f=h+\overline g\in K_H^0$, and
$S_H(f)(0)=4$.
By \eqref{eq-consequence}, we have
$h''(0)=g''(0)=0$ and $h'''(0)=\cl(f)=4$. 
\par\smallskip

Let us first show that the dilatation of $f$ equals $\omega(z)=z^2$. Notice that to do so, by the Schwarz lemma, it suffices to check that $\omega''(0)=g'''(0)=2$.

\par\smallskip
Set $b=g'''(0)/2$, so that $|b|\leq1$. To show that $b=1$, we return to the analytic shears
$\varphi_\theta=h-e^{2i\theta}g$ considered in the introduction. By the shear theorem, the function $\Phi_\theta(z)=e^{-i\theta}\varphi_\theta(e^{i\theta}z)$
is univalent and convex in the direction of the real axis (see \cite[Theorem~5.7]{C-SS}). Moreover, a straightforward calculation shows that  
\[
 \Phi_\theta'(0)=1,\qquad \Phi_\theta''(0)=0,\qquad
 \frac{\Phi_\theta'''(0)}2=e^{2i\theta}(2-be^{2i\theta}).
\]

Since $|b|\leq1$, the imaginary parts of
$2e^{2i\theta}-be^{4i\theta}$ at
$\theta=-\pi/12$ and $\theta=\pi/12$
are, respectively, nonpositive and nonnegative.
Moreover, for $|\theta|\leq\pi/12$,
\[
 \Re\{2e^{2i\theta}-be^{4i\theta}\}
 \geq 2\cos(2\theta)-|b|
 \geq\sqrt3-1>0.
\]
Hence we may choose $\theta$ so that
$c=\Phi_\theta'''(0)/2$ is real and positive.
For this choice of $\theta$, we have
\[
 c=|2-be^{2i\theta}|\geq2-|b|\geq1.
\]
\par\smallskip
Since $i\Phi_\theta$ is convex in the direction of the
imaginary axis, it follows from \cite[Thm.~1]{RZ} that,
for some $\mu,\nu\in\R$, the analytic function
\[
 q(z)=e^{i\mu}
 (1-2ze^{-i\mu}\cos\nu+z^2e^{-2i\mu})
\ \Phi_\theta'(z)
\]
has nonnegative real part in $\D$.
Since $\Phi_\theta'(0)=1$, $\Phi_\theta''(0)=0$,
and $\Phi_\theta'''(0)=2c$, we have
\[
 \Phi_\theta'(z)=1+cz^2+\cdots
\]
and hence
\[
 q(z)=e^{i\mu}-2\cos\nu\,z
 +(ce^{i\mu}+e^{-i\mu})z^2+\cdots.
\]
Carath\'eodory's estimate for the coefficients of
an analytic function with nonnegative real part
gives
\[
 |ce^{i\mu}+e^{-i\mu}|
 \leq2\Re\{q(0)\}=2\cos\mu.
\]
Squaring both sides and using that $c$ is real, we obtain
$(c-1)^2+4(c-1)\cos^2\mu\leq0$. Since $c\geq1$, we necessarily have $c=1$.

\par\smallskip
Recall now that
\[
 1=c=|2-be^{2i\theta}|\geq2-|b|\geq1.
\]
Hence equality holds throughout. In particular,
$|b|=1$ and $be^{2i\theta}=1$.
Using again the expression for $c$, we obtain
\[
 1=c=e^{2i\theta}(2-be^{2i\theta})=e^{2i\theta},
\]
and therefore $b=1$. The equality case of the Schwarz lemma
applied to $\omega(z)/z$ gives, as announced,  $\omega(z)=z^2$.

\par\smallskip
Recall that  $h+g$ is univalent in $\D$. Using that  $h'(0)=1$, 
$g'(0)=h''(0)=g''(0)=0$, $h'''(0)=4$, and
$g'''(0)=2$, we have
\[
 (h+g)(z)=z+z^3+\cdots.
\]
Thus the function
\[
 \frac{1}{(h+g)(1/z)}
 =z+\sum_{n=1}^\infty\frac{b_n}{z^n},
 \qquad |z|>1,
\]
is univalent in the exterior of the unit disk
and $b_1=-1$. Since $|b_1|=1$, the equality case
of the area theorem implies that $b_n=0$ for all
$n\geq2$. Therefore,
\begin{equation}\label{eq-final}
 h(z)+g(z)=\frac{z}{1-z^2}.
\end{equation}
Differentiating \eqref{eq-final} and using that
$g'(z)=z^2h'(z)$, we recover \eqref{eq-strip}.
Hence $f=f_0$.

\par\smallskip
Undoing the normalizations made at the beginning
of the proof, we conclude that
$f=A\circ f_0\circ\varphi$, where $A$ is a locally
univalent affine harmonic mapping and $\varphi$
is an automorphism of $\D$ with $\varphi(z_0)=0$. Conversely, if $f$ is of this form, the chain rule,
the affine invariance of the harmonic Schwarz\-ian
derivative, and the fact that $S_H(f_0)(0)=4$ give $(1-|z_0|^2)^2|S_H(f)(z_0)|=4.$
\end{proof}

\section*{AI disclosure}

During the preparation of this work, the authors used
Claude (Anthropic) to explore the extremal problem
numerically for admissible configurations and to test the
main lemmas on explicit examples. ChatGPT (OpenAI) was
later used to simplify the authors' original proof of
Proposition~\ref{prop-extremal}, to assist in the analysis
of the case of equality in Theorem~\ref{thm-main}, and
to further refine the exposition of the paper.

\end{document}